\documentclass[11pt]{amsart}
\usepackage[utf8]{inputenc}
\usepackage[T1]{fontenc}
\usepackage{lmodern}
\usepackage{amsmath,amssymb,amsthm}
\usepackage[shortlabels]{enumitem}
\usepackage{xcolor}
\usepackage{tikz}
\usetikzlibrary{arrows.meta,calc,shapes.geometric}
\usepackage[colorlinks,linkcolor={red!50!black},citecolor={green!40!black}]{hyperref}
\usepackage[capitalise,nameinlink]{cleveref}
\usepackage[margin=27mm]{geometry}
\usepackage{mathrsfs}  

\newtheorem{theorem}{Theorem}[section]
\newtheorem{lemma}[theorem]{Lemma}
\newtheorem{claim}[theorem]{Claim}
\newtheorem{proposition}[theorem]{Proposition}
\newtheorem{corollary}[theorem]{Corollary}

\theoremstyle{definition}
\newtheorem{definition}[theorem]{Definition}

\crefname{conjecture}{Conjecture}{Conjectures}

\definecolor{fblue}{RGB}{0,70,170}
\definecolor{fred}{RGB}{190,35,35}
\definecolor{fgreen}{RGB}{30,130,60}

\newcommand{\eps}{\varepsilon}
\newcommand{\N}{\mathbb{N}}
\newcommand{\cR}{\mathcal{R}}
\newcommand{\cP}{\mathcal{P}}
\newcommand{\cC}{\mathscr{C}}
\newcommand{\upcl}[1]{\lfloor #1\rfloor}
\newcommand{\downcl}[1]{\lceil #1\rceil}
\newcommand{\sdowncl}[1]{\mathring{\lceil #1\rceil}}
\DeclareMathOperator{\height}{ht}

\title{Connected ray graphs for all ends}

\author{Max Pitz}
\address{Universit\"at Hamburg, Department of Mathematics, Bundesstra\ss e 55 (Geomatikum), 20146 Hamburg, Germany}
\email{max.pitz@uni-hamburg.de}

\author{Jan Tietgen}
\address{CAU Kiel, Department of Mathematics, Heinrich-Hecht-Platz 6 (Mathematisches Seminar), 24118 Kiel, Germany}
\email{tietgen@math.uni-kiel.de}

\begin{document}

\begin{abstract}
Given a set of disjoint rays $\cR$ in a graph $G$, the ray graph $K(\cR)$ has vertex set~$\cR$, two rays being adjacent if they are joined by infinitely many disjoint paths that meet no other ray of~$\cR$.

Halin, who introduced ray graphs in the proof of his 1965 grid theorem, conjectured in 2000 that every end~$\eps$ contains $\deg(\eps)$ disjoint rays whose ray graph is connected in a strong sense: the path families witnessing distinct adjacencies are independent, all their paths being internally disjoint from each other and from the rays.
For ends of finite degree this is straightforward, and for ends of degree~$\aleph_0$ it follows from the grid theorem.
But in 2023, Geschke, Kurkofka, Melcher and Pitz refuted the conjecture for an end of degree~$\aleph_1$.

In this paper we establish a more modest version of Halin's conjecture by showing that every uncountable set $\cR$ of disjoint rays in an end has a subset of size~$|\cR|$ whose ray graph is complete.
\end{abstract}

\maketitle

\section{Introduction}

Let $\cR$ be a set of disjoint rays in a graph~$G$.
Following Halin~\cite[\S3]{Halin65}, we call two rays $R,R'\in\cR$ \emph{adjacent} in~$\cR$ if $G$ contains infinitely many disjoint $R$--$R'$ paths that meet no other ray in~$\cR$.
The \emph{ray graph} $K(\cR)$ is the graph on $\cR$ whose edges are the pairs of adjacent rays~\cite{Pitz}.

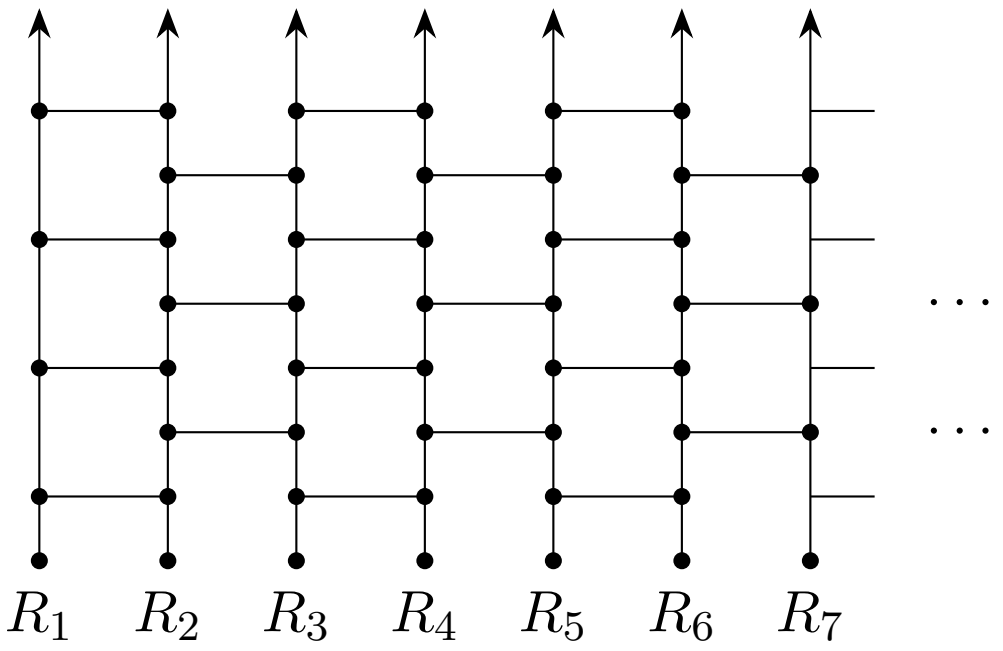
\begin{figure}[ht]
\centering
\begin{tikzpicture}[scale=0.85,
  vtx/.style={circle,fill,inner sep=0pt,minimum size=3.2pt}]
  \foreach \i in {1,...,7} {
    \pgfmathsetmacro{\x}{\i-1}
    \draw[-{Stealth[length=2mm]}] (\x,0) -- (\x,4.3);
    \node[vtx] at (\x,0) {};
    \node[below] at (\x,-0.08) {$R_{\i}$};
  }
  \foreach \i in {1,3,5} {
    \foreach \r in {1,3,5,7} {
      \draw (\i-1,\r/2) -- (\i,\r/2);
      \node[vtx] at (\i-1,\r/2) {}; \node[vtx] at (\i,\r/2) {};
    }
  }
  \foreach \i in {2,4,6} {
    \foreach \r in {2,4,6} {
      \draw (\i-1,\r/2) -- (\i,\r/2);
      \node[vtx] at (\i-1,\r/2) {}; \node[vtx] at (\i,\r/2) {};
    }
  }
  \foreach \r in {1,3,5,7} { \draw (6,\r/2) -- (6.5,\r/2); }
  \node at (7.2,1) {$\cdots$};
  \node at (7.2,2) {$\cdots$};
\end{tikzpicture}
\caption{The hexagonal quarter-grid with vertical rays~$R_i$, after~\cite[Figure~1]{KMP}.}
\label{fig_hexgrid}
\end{figure}

Halin introduced ray graphs in his proof of the grid theorem.
He first showed that every end~$\eps$ of $G$ contains a set of disjoint rays of maximum cardinality~\cite{Halin65}. This cardinality is the \emph{degree} $\deg(\eps)$ of~$\eps$, and a set of $\deg(\eps)$ disjoint rays in $\eps$ is \emph{degree-witnessing}.
He then showed that every end of infinite degree contains a countably infinite set $\cR$ of disjoint rays whose ray graph, taken in a suitable subgraph of~$G$, is a ray~\cite[Satz~4]{Halin65}, and thinned out the witnessing paths greedily to obtain a subdivided hexagonal quarter-grid~\cite[Satz~4$'$]{Halin65} (\cref{fig_hexgrid}).

We call the families of paths witnessing the adjacencies in a ray graph \emph{independent} if all their paths are internally disjoint from each other and from the rays. 
For countable~$\cR$, thinning out the witnessing paths greedily yields independent families witnessing all adjacencies of $K(\cR)$ at once (\cref{CountableRayGraph}).

Halin~\cite[Conjecture~6.1]{Halin} conjectured that a similar phenomenon should hold also for uncountable end degrees: that every end~$\eps$ contains $\deg(\eps)$ disjoint rays whose ray graph is connected, witnessed by independent path families.
For a cardinal~$\kappa$, a \emph{$\kappa$-star-of-rays} consists of a \emph{central ray} and $\kappa$ \emph{leaf rays}, all disjoint, each leaf ray joined to the central ray by infinitely many disjoint paths, all these paths internally disjoint from each other and from the rays~\cite{GKMP}.
A connected graph with $\aleph_1$ vertices has a vertex of uncountable degree, so for ends of degree~$\aleph_1$, Halin's conjecture asks for an $\aleph_1$-star-of-rays~\cite[\S6]{Halin}.
Geschke, Kurkofka, Melcher and Pitz~\cite{GKMP} showed that such a star need not exist, which refutes Halin's conjecture for ends of degree~$\aleph_1$.
Their example is built on a special Aronszajn tree~$T$: every node $t$ of $T$ is replaced by a ray~$R_t$, and $R_t$ is joined by infinitely many disjoint edges to the ray of the predecessor of~$t$, or, if $t$ is a limit, by one edge each to the rays $R_{t_0},R_{t_1},\dots$ of a suitable sequence $t_0<t_1<\cdots$ cofinal below~$t$.
The resulting graph has a unique end, which has degree~$\aleph_1$ but contains no $\aleph_1$-star-of-rays.

As noted above, the adjacencies in the ray graph of a countable set of rays can always be witnessed by independent families (\cref{CountableRayGraph}).
Without independence, Halin's conjecture asks for $\deg(\eps)$ disjoint rays in~$\eps$ whose ray graph is connected.
For ends of uncountable degree, we prove this in the following form, in which the set of rays we start with can be prescribed:

\begin{theorem}\label{MainTheorem}
Let $\eps$ be an end of a graph~$G$, and let $\cR$ be an uncountable set of disjoint rays in~$\eps$.
Then $\cR$ has a subset $\cR'$ with $|\cR'|=|\cR|$ whose ray graph $K(\cR')$ is complete.
\end{theorem}

\begin{corollary}\label{KPAll}
Every end of uncountable degree contains a degree-witnessing set of rays whose ray graph is complete.
\end{corollary}

\Cref{KPAll} follows from \cref{MainTheorem} applied to a degree-witnessing set of rays, as a subset of the same size is again degree-witnessing.

For $|\cR|>\aleph_1$, \cref{MainTheorem} follows at once from Hajnal's free set theorem~\cite{Hajnal61}, a classical result of combinatorial set theory (\cref{sec_higher}).
The main work is at~$\aleph_1$, where the free set theorem does not apply.
Assuming that $G$ contains no $\aleph_1$-star-of-rays whose leaf rays belong to~$\cR$, we construct a normal partition tree of a subgraph of~$G$ that encodes how the rays in $\cR$ attach to each other. It starts from a ray $R\in\cR$, and each of its parts contains rays of~$\cR$ (\cref{sec_tree}).
Its parts and its levels are countable.
If this partition tree has an uncountable antichain, then selecting one ray of $\cR$ from each part indexed by the antichain gives rays that are all adjacent to~$R$, each joined to $R$ by infinitely many disjoint paths inside the down-closure of its part, and thus avoiding all the other selected rays.

Thus it remains to show that the partition tree always has an uncountable antichain (\cref{sec_antichain}).
If, for some~$\gamma$, every level above~$\gamma$ has a node such that the parts above it have infinitely many neighbours in the parts below level~$\gamma$, then rays of $\cR$ in these parts can be joined to these neighbours uncountably often, which yields an $\aleph_1$-star-of-rays whose leaf rays belong to~$\cR$. Otherwise, a single application of the pressing-down lemma yields an uncountable antichain.

\medskip
\textbf{Statement on the use of AI.} 
For ends of degree $\aleph_1$, \cref{KPAll} was proved in the second author's 2024 master's thesis~\cite[Theorem~4.10]{Tietgen} under the assumption that there are no Suslin trees (or that all Aronszajn trees are special). \Crefrange{sec_prelims}{sec_tree} are taken from that thesis with minimal changes. 
A first proof of the full ZFC result, showing that the order trees in question always have uncountable antichains, was found by Anthropic's AI model Claude (Opus 5.5). We then simplified this proof and sharpened it so that it applies to prescribed sets of rays (\cref{sec_antichain}). Finally, the short proof in \cref{sec_higher} that Hajnal's free set theorem~\cite{Hajnal61} implies \cref{MainTheorem} for $|\cR|\ge\aleph_2$ was pointed out by Claude.

\section{Preliminaries}\label{sec_prelims}

Our notation and terminology for graphs follow Diestel's textbook~\cite{DiestelBook} and, for infinite graphs, the first author's textbook~\cite{Pitz}. For set theory we follow Jech~\cite{Jech} and Kunen~\cite{Kunen}.
The natural numbers $\N$ include~$0$.

\emph{Paths and ends.}
For a subgraph or set of vertices $H$ of $G$, an \emph{$H$-path} is a non-trivial path that meets $H$ exactly in its two endvertices.
Two rays $R_1,R_2$ are \emph{equivalent} if for every finite set $X$ of vertices some component of $G-X$ contains all but finitely many vertices of $R_1\cup R_2$. The equivalence classes are the \emph{ends} of~$G$.
For an end $\eps$ and a finite set $X$ of vertices, $C(X,\eps)$ denotes the component of $G-X$ that contains a tail of every ray in~$\eps$.
The \emph{degree} of $\eps$ is the maximum cardinality of a set of disjoint rays in~$\eps$, which exists by a result of Halin~\cite{Halin65}. A set of disjoint rays in $\eps$ of this cardinality is \emph{degree-witnessing}.

Following Polat~\cite{Polat}, a set $U$ of vertices of $G$ is \emph{concentrated} in an end $\eps$ if $U\setminus C(X,\eps)$ is finite for every finite set $X$ of vertices, and a one-ended graph is \emph{concentrated in its end} if its vertex set is concentrated in its unique end.

In this paper, a \emph{comb} is the union of a ray with infinitely many disjoint paths of length at least one that have precisely their first vertex on the ray.
The ray is the \emph{spine} of the comb, the last vertices of these paths are its \emph{teeth}, and the comb minus its teeth is its \emph{interior}.
Two combs are \emph{internally disjoint} if they intersect in at most their teeth.
For a set $U$ of vertices and an end~$\eps$, an \emph{$\eps$--$U$ comb} is a comb whose spine belongs to~$\eps$, whose teeth lie in~$U$, and whose interior avoids~$U$.
Any two distinct internally disjoint combs have disjoint spines.

\emph{Order trees.}
A partially ordered set $(T,\le)$ is an \emph{order tree} if it has a unique minimal element, its \emph{root}, and the \emph{down-closure} $\downcl t:=\{t'\in T\colon t'\le t\}$ of every $t\in T$ is well-ordered.
We write $\sdowncl t:=\downcl t\setminus\{t\}$, and $\upcl t:=\{t'\in T\colon t'\ge t\}$ for the \emph{up-closure} of~$t$.
The \emph{height} $\height(t)$ of $t$ is the order type of $\sdowncl t$, the $\alpha$th \emph{level} of $T$ is $T^\alpha:=\{t\in T\colon \height(t)=\alpha\}$, and $T^{<\alpha}$, $T^{\le\alpha}$ are defined accordingly.
A node $t'$ is a \emph{successor} of~$t$, and $t$ the \emph{predecessor} of~$t'$, if $t<t'$ and there is no node strictly between them. A node other than the root that is not a successor is a \emph{limit}.
A linearly ordered subset of $T$ is a \emph{chain}. 
The maximal chains of $T$ are its \emph{branches}, and the \emph{height} of $T$ is the supremum of the order types of its branches.
An \emph{Aronszajn tree} is an order tree of height $\omega_1$ with neither uncountable levels nor uncountable branches.
It is \emph{special} if its nodes can be partitioned into countably many antichains.

\begin{definition}[Brochet and Diestel~\cite{BrochetDiestel}]\label{def_Tgraph}
An order tree $T$ is \emph{normal} in a graph $G$ if $V(G)=T$ and the endvertices of every edge of $G$ are comparable in~$T$.
A graph $G$ is a \emph{$T$-graph} if $T$ is normal in $G$ and, for every $t\in T$ other than the root, the set of neighbours of $t$ in $\sdowncl t$ is cofinal in~$\sdowncl t$.
\end{definition}

\begin{definition}[{Kurkofka and Pitz~\cite[Definition~6.1]{KurkofkaPitz}}]\label{def_NPT}
A pair $(T,\mathcal V)$ is a \emph{normal partition tree} of a graph $G$ if $T$ is an order tree and $\mathcal V=\{V_t\colon t\in T\}$ is a partition of $V(G)$ into connected sets such that the graph obtained from $G$ by contracting every set $V_t$ to a vertex~$t$, and deleting multiple edges and loops, is a $T$-graph.
\end{definition}

If one requires in addition that $|V_t| \in \{1,\operatorname{cf}(\height(t))\}$ for every~$t$, this is the notion of Brochet and Diestel~\cite{BrochetDiestel}, who showed that every connected graph has a normal partition tree in their sense.

\begin{lemma}\label{Bands}
Let $(T,\{V_t\colon t\in T\})$ be a normal partition tree of a graph~$G$, let $t\in T$, and let $\beta>\height(t)$ be an ordinal.
Then $\bigcup\{V_s\colon s\in\upcl t,\ \height(s)<\beta\}$ is connected.
\end{lemma}

\begin{proof}
We show by induction on $\height(s)$ that for every $s\in\upcl t$ the set $V_s$ is joined to $V_t$ inside $\bigcup\{V_{s'}\colon t\le s'\le s\}$. As all the sets $V_s$ are connected, this implies the lemma.
For $s=t$ there is nothing to show.
If $s>t$, then $t\in\sdowncl s$, and as the down-neighbours of $s$ in the $T$-graph of \cref{def_NPT} are cofinal in~$\sdowncl s$, some down-neighbour $s'$ of $s$ satisfies $t\le s'<s$.
So $G$ has a $V_s$--$V_{s'}$ edge, and we apply the induction hypothesis to~$s'$.
\end{proof}

Let $\cR$ be a set of disjoint rays in~$G$.
Two rays $R,R'\in\cR$ are \emph{adjacent with respect to~$\cR$} if $G$ contains infinitely many disjoint $R$--$R'$ paths that meet no other ray in~$\cR$, and the \emph{ray graph} $K(\cR)$ is the graph on $\cR$ whose edges are the pairs of adjacent rays; see Halin~\cite[\S3]{Halin65}, and~\cite[Section~3.3]{Pitz} for finite~$\cR$.
Adjacent rays are equivalent, so all rays in a component of $K(\cR)$ belong to the same end.
Adjacency depends on~$\cR$. For $\cR'\subseteq\cR$, two rays of $\cR'$ that are adjacent with respect to $\cR$ are adjacent with respect to~$\cR'$, but not necessarily conversely.

Independent families of witnessing paths and $\kappa$-stars-of-rays, with their central and leaf rays, were defined in the introduction.

\begin{proposition}
\label{CountableRayGraph}
If $\cR$ is countable, then the adjacencies of $K(\cR)$ can be witnessed by independent families of paths.
\end{proposition}

\begin{proof}
This is the method from Halin's proof of~\cite[Satz~4]{Halin65}.
For every edge $e=RR'$ of $K(\cR)$ fix an infinite set $\cP_e$ of disjoint $R$--$R'$ paths that meet no other ray in~$\cR$.
As $\cR$ is countable, there is a sequence $e_1,e_2,\dots$ that lists every edge of $K(\cR)$ infinitely often.
For each $k\ge1$ we recursively choose a path $P_k\in\cP_{e_k}$ that avoids the finitely many vertices of $P_1,\dots,P_{k-1}$. %
The paths $P_k$ are pairwise disjoint and meet $\bigcup\cR$ only in their endvertices, and every edge of $K(\cR)$ receives infinitely many of them.
\end{proof}

Deleting the central ray of a star in a ray graph leaves a complete ray graph:

\begin{lemma}\label{CentreDeletion}
Let $\cR$ be a set of disjoint rays, and let $R_c$ be a ray that avoids all rays in $\cR$ and is adjacent to every ray of $\cR$ in $K(\cR\cup\{R_c\})$.
Then $K(\cR)$ is complete.
\end{lemma}

\begin{proof}
Let $R\ne R'$ be rays in~$\cR$, and let $\cP$ and $\cP'$ be infinite sets of disjoint $R$--$R_c$ paths and of disjoint $R'$--$R_c$ paths, respectively, that meet no other ray in $\cR\cup\{R_c\}$, and let $H:=R\cup R'\cup R_c\cup\bigcup\cP\cup\bigcup\cP'$.
In~$H$, the rays $R$ and $R'$ are both equivalent to~$R_c$, and hence to each other. %
So $H$ contains infinitely many disjoint $R$--$R'$ paths, %
and these meet no other ray of~$\cR$, as $H$ does not.
\end{proof}

We use the following lemma to find $\aleph_1$-stars-of-rays.

\begin{lemma}[{Geschke, Kurkofka, Melcher and Pitz~\cite[Lemma~2.1]{GKMP}}]\label{CountableCore}
Let $\eps$ be an end of a graph $G$ and $U$ a countable set of vertices.
If there is an uncountable set $\cC$ of internally disjoint $\eps$--$U$ combs in~$G$, then $G$ contains an $\aleph_1$-star-of-rays whose leaf rays are spines of combs in~$\cC$.
\end{lemma}

\section{One-ended graphs concentrated in their end}\label{sec_concentrated}

A graph~$G$ has \emph{rank}~$0$ if it is finite, and rank~$\alpha$ if it does not have smaller rank and there is a finite set $U$ of vertices such that every component of $G-U$ has rank less than~$\alpha$.
A graph has a rank if and only if it is rayless~\cite[Lemma~8.5.2]{DiestelBook}.

\begin{lemma}\label{ConcentratedCriterion}
A graph $G$ is one-ended and concentrated in its end if and only if, for every finite set $X$ of vertices, $G-X$ has finitely many finite components and exactly one infinite component.
\end{lemma}

\begin{proof}
Let $G$ be one-ended and concentrated in its end~$\eps$, and let $X$ be a finite set of vertices.
Only finitely many vertices of $G$ lie outside the infinite component $C(X,\eps)$, so all other components of $G-X$ are finite, and there are only finitely many of them.

Conversely, suppose first that $G$ is not one-ended.
If $G$ has two distinct ends, then some finite set $X$ separates two of their rays, and $G-X$ has two infinite components.
If $G$ is rayless and finite, or has infinitely many components, we take $X=\emptyset$.
Otherwise $G$ is infinite and rayless with finitely many components, so it has a rank, which is not~$0$.
Let $U$ be a finite set of vertices such that every component of $G-U$ has smaller rank than~$G$.
If $G-U$ had only finitely many components, the rank of $G$ would be at most their maximum rank. So $G-U$ has infinitely many components, and $X=U$ is as desired.
Finally, if $G$ is one-ended but not concentrated in its end~$\eps$, there is a finite set $X$ such that infinitely many vertices of $G$ lie neither in $X$ nor in $C(X,\eps)$. Then $G-X$ has infinitely many components or a second infinite component.
\end{proof}

\begin{corollary}\label{CombConcentrated}
Rays and combs are one-ended and concentrated in their end.
Adding edges to a graph that is one-ended and concentrated in its end yields a graph with the same property.
\end{corollary}

\begin{proof}
Deleting a finite set of vertices from a ray or a comb leaves finitely many finite components and one infinite component.
Adding edges to a graph only merges components, which preserves the criterion of \cref{ConcentratedCriterion}.
\end{proof}

\begin{lemma}\label{AddCombs}
Let $G$ be one-ended and concentrated in its end, and let $\cC$ be a set of internally disjoint combs such that each $C\in\cC$ meets $G$ exactly in an infinite set of its teeth.
Then $H:=G\cup\bigcup\cC$ is one-ended and concentrated in its end.
\end{lemma}

\begin{proof}
Let $X$ be a finite set of vertices of~$H$. By \cref{ConcentratedCriterion} it suffices to show that $H-X$ has finitely many finite components and a single infinite component.
By \cref{CombConcentrated} and the assumption on~$G$, every finite component of $H-X$ contains a finite component of $G-X$ or of $C-X$ for some $C\in\cC$ whose interior meets~$X$.
As $X$ meets the interiors of only finitely many combs in~$\cC$, there are only finitely many such components.
Moreover, $G-X$ has a unique infinite component, and every comb $C\in\cC$ has infinitely many teeth in $G-X$, all but finitely many of them in that component. So $H-X$ has a unique infinite component.
\end{proof}

A set $U$ of vertices is \emph{dense} in a tree $S$ if for every edge $e$ of $S$ both components of $S-e$ meet~$U$.

\begin{lemma}\label{AddCofinalTree}
Let $G$ be a one-ended graph that is concentrated in its end, and let $S$ be a tree in which $V(G)$ is dense.
Then $H:=G\cup S$ is one-ended and concentrated in its end.
\end{lemma}

\begin{proof}
If $S$ has no edge, then $H$ has at most one vertex more than~$G$, and the assertion is clear. So assume that $S$ has an edge.
Let $X\subseteq V(H)$ be finite.
By \cref{ConcentratedCriterion} it suffices to show that $H-X$ has finitely many finite components and a single infinite component.
As $G$ is one-ended and concentrated in its end, $G-X$ has only finitely many finite components~$C_i$, $i\in I$, and a single infinite component~$D$.
Since paths in a tree are unique, for any finite set $U$ of vertices only finitely many vertices of $S$ lie on $U$-paths in~$S$.
So only finitely many vertices of $S$ lie on $(X\cup\bigcup_{i\in I}C_i)$-paths in~$S$. Let $S'$ be the set of these vertices.
Let $v$ be a vertex of $S-S'-X$ that does not lie in~$G$.
As $V(G)$ is dense in~$S$, the leaves of $S$ lie in~$G$. So $v$ has neighbours in two components of $S-v$, both of which meet~$V(G)$, and $v$ lies on a $V(G)$-path $P$ in~$S$.
Following $P$ from $v$ in either direction, we reach $X\cup\bigcup_{i\in I}C_i$ or an endvertex of $P$ in $V(G)\setminus(X\cup\bigcup_{i\in I}C_i)\subseteq D$.
As $v\notin S'$, the latter happens in at least one direction, so $v$ is joined to $D$ in $H-X$.
Hence all vertices in finite components of $H-X$ lie in $\bigcup_{i\in I}C_i$ or in~$S'$, which are finite, and $H-X$ has a single infinite component.
\end{proof}

\section{The normal partition tree}\label{sec_tree}

Throughout this section, let $G$ be a graph, $\eps$ an end of~$G$, and $\cR$ a set of $\aleph_1$ disjoint rays in~$\eps$. Fix a ray $R\in\cR$.
Recall that two rays are \emph{equivalent} if and only if there are infinitely many disjoint paths between them~\cite[Chapter~8]{DiestelBook}.
We construct a normal partition tree $(T,\{U_t\colon t\in T\})$ of a subgraph of $G$ whose parts contain rays of~$\cR$.
Most of its properties will be shown under the assumption
\begin{enumerate}
\item[$(\dagger)$] $G$ contains no $\aleph_1$-star-of-rays all of whose leaf rays belong to~$\cR$,
\end{enumerate}
and we shall say explicitly when we use it.

\emph{The construction.}
We construct an order tree $T$ level by level, together with disjoint connected sets $U_t$ of vertices for $t\in T$, its \emph{parts}.
For $T'\subseteq T$ we write $U(T'):=\bigcup\{U_t\colon t\in T'\}$, and for an ordinal $\alpha\le\omega_1$ we write
\[Z_\alpha:=U(T^{<\alpha}),\]
so that $Z_{\alpha+1}=U(T^{\le\alpha})$.
We define the levels $T^\alpha$ for $\alpha<\omega_1$ recursively such that for every~$\alpha$:
\begin{enumerate}[(N1)]
\item every component of $G-Z_{\alpha+1}$ that contains a ray from $\cR$ has all its neighbours in $U(\sigma)$ for some chain $\sigma\subseteq T^{\le\alpha}$,
\item every component of $G-Z_{\alpha+1}$ that contains a ray from $\cR$ has a neighbour in some part $U_t$ with $t\in T^\alpha$.
\end{enumerate}
We begin with $T^0:=\{r\}$ for a root~$r$, and $U_r:=V(R)$.
This clearly satisfies (N1) and~(N2), as every component of $G-V(R)$ has all its neighbours in~$U_r$, and one that contains a ray of $\cR$ has a neighbour on~$R$, as that ray is equivalent to~$R$.

Now let $1\le\alpha<\omega_1$, and assume that $T^\beta$ has been defined for all $\beta<\alpha$ such that (N1) and (N2) hold for all $\beta<\alpha$.
Let $C$ be a component of $G-Z_\alpha$ that contains a ray from~$\cR$, and let $\theta_C$ be the set of nodes $t\in T^{<\alpha}$ with $U_t\cap N(C)\ne\emptyset$, so that $N(C)\subseteq U(\theta_C)$.
We show that $\theta_C$ is a chain that contains, for every $\beta<\alpha$, a node of height at least~$\beta$.

First, suppose that $\theta_C$ contains incomparable nodes $t$ and~$t'$.
Let $\beta:=\max(\height(t),\height(t'))$. Then $\beta<\alpha$.
Since $Z_{\beta+1}\subseteq Z_\alpha$, the set $C$ lies in a component $C'$ of $G-Z_{\beta+1}$, which contains a ray from~$\cR$.
The neighbours of $C$ in $U_t$ and $U_{t'}$ lie in $Z_{\beta+1}$ and are neighbours of~$C'$, so $t$ and $t'$ are comparable by (N1) for~$\beta$, a contradiction.

Second, suppose that all nodes of $\theta_C$ have height less than $\beta$ for some $\beta<\alpha$.
Then $N(C)\subseteq Z_\beta$, so $C$ is a component of $G-Z_{\beta+1}$.
As $C$ contains a ray from~$\cR$, it has a neighbour in a part $U_t$ with $t\in T^\beta$, by (N2) for~$\beta$, a contradiction.

Hence the down-closure $\downcl{\theta_C}$ of $\theta_C$ is a chain of $T^{<\alpha}$ that contains a node of every height below~$\alpha$.
By Zorn's lemma there is a maximal family $\cC_C$ of internally disjoint $\eps$--$U(\theta_C)$ combs in $G[C\cup U(\theta_C)]$ whose spines belong to~$\cR$.

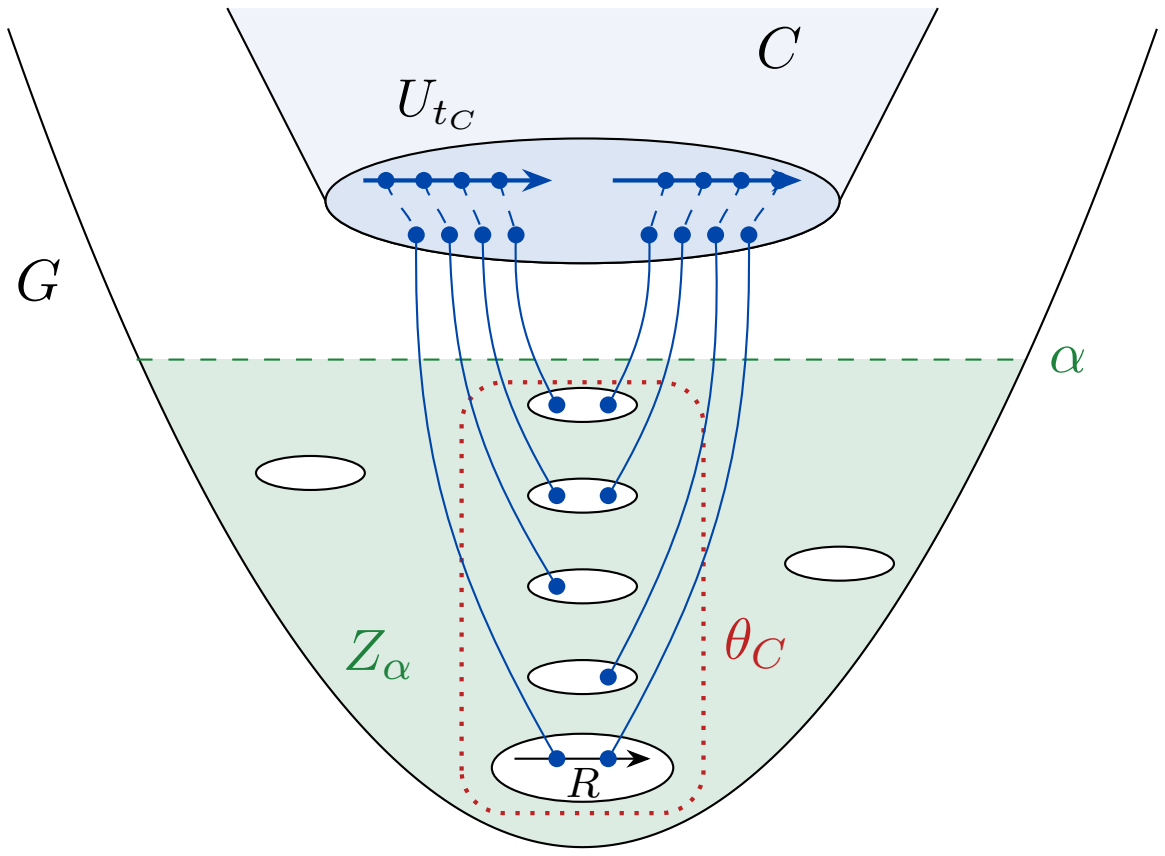
\begin{figure}[ht]
\centering
\begin{tikzpicture}[scale=1.0,
yscale=0.75,
  dot/.style={circle,fill,inner sep=0pt,minimum size=3.2pt}]
\def\outline{plot[domain=-3.8:3.8,samples=80,smooth] (\x,{-0.7+0.5*\x*\x})}
\begin{scope}
  \clip \outline -- cycle;
  \fill[fgreen!15] (-4,-1) rectangle (4,3.6);
\end{scope}
\draw \outline;
\draw[fgreen,dashed] (-2.95,3.6) -- (2.95,3.6) node[right] {$\alpha$};
\node[fgreen] at (-1.35,1.0) {$Z_\alpha$};
\node at (-3.6,4.3) {$G$};
\draw[fred,dotted,thick,rounded corners=8pt] (-0.8,-0.4) rectangle (0.8,3.4);
\node[fred] at (1.15,1.1) {$\theta_C$};
\foreach \y in {0.8,1.6,2.4,3.2} {\draw[fill=white] (0,\y) ellipse (0.36 and 0.15);}
\draw[fill=white] (0,0) ellipse (0.6 and 0.3);
\draw[-{Stealth[length=1.6mm]}] (-0.45,0.08) -- (0.45,0.08);
\node[font=\scriptsize] at (0,-0.13) {$R$};
\draw[fill=white] (-1.8,2.6) ellipse (0.36 and 0.15);
\draw[fill=white] (1.7,1.8) ellipse (0.36 and 0.15);
\def\cone{(-2.35,6.7) -- (-1.7,5.0) arc[start angle=180,end angle=360,x radius=1.7,y radius=0.55] -- (2.35,6.7)}
\fill[fblue!6] \cone -- cycle;
\draw \cone;
\node at (1.3,6.35) {$C$};
\draw[fill=fblue!14] (0,5.0) ellipse (1.7 and 0.55);
\node[font=\small] at (-0.95,5.85) {$U_{t_C}$};
\draw[fblue,thick,-{Stealth[length=2mm]}] (-1.45,5.18) -- (-0.2,5.18);
\draw[fblue,thick,-{Stealth[length=2mm]}] (0.2,5.18) -- (1.45,5.18);
\begin{scope}[fblue]
  \foreach \x/\xx/\y in {-1.3/-1.1/0.08,-1.05/-0.88/1.6,-0.8/-0.66/2.4,-0.55/-0.44/3.2} {
    \node[dot] at (\x,5.18) {};
    \draw[dashed] (\x,5.18) to[out=-80,in=100] (\xx,4.7);
    \node[dot] at (\xx,4.7) {};
    \draw (\xx,4.7) to[bend right=12] (-0.17,\y) node[dot] {};
  }
  \foreach \x/\xx/\y in {1.3/1.1/0.08,1.05/0.88/0.8,0.8/0.66/2.4,0.55/0.44/3.2} {
    \node[dot] at (\x,5.18) {};
    \draw[dashed] (\x,5.18) to[out=-100,in=80] (\xx,4.7);
    \node[dot] at (\xx,4.7) {};
    \draw (\xx,4.7) to[bend left=12] (0.17,\y) node[dot] {};
  }
\end{scope}
\end{tikzpicture}
\caption{Selecting a maximal family of combs from $C$ to $U(\theta_C)$.}
\label{fig_construction}
\end{figure}

This family $\cC_C$ is non-empty. Indeed, $C$ contains a ray $R'\in\cR$, which is equivalent to $R\subseteq Z_1\subseteq Z_\alpha$, so there are infinitely many disjoint $R'$--$R$ paths, and cutting each of them at its first vertex outside~$C$, which lies in $N(C)\subseteq U(\theta_C)$, gives such a comb with spine~$R'$.
Let $U_{t_C}$ consist of the vertices of the combs in $\cC_C$ other than their teeth, together with the vertices of a tree $S_C\subseteq C$ that meets every comb in $\cC_C$ and in which the set of these vertices is dense (\cref{fig_construction}).
Such a tree exists as $C$ is connected: take a spanning tree of the union of the interiors of the combs in $\cC_C$ together with, for each of these combs, a path in $C$ from its interior to the interior of one fixed comb, and let $S_C$ be the union of all paths in this spanning tree between vertices of the interiors of the combs.
The teeth lie in $U(\theta_C)$, and all other vertices of the combs lie in~$C$, so $U_{t_C}$ is a connected subset of~$C$. It is countable if $\cC_C$ is, as $S_C$ lies in the union of the combs and of one path for each comb.
We add $t_C$ as a new node on top of the chain $\downcl{\theta_C}$, that is, with $\sdowncl{t_C}=\downcl{\theta_C}$, and let $T^\alpha$ consist of all these nodes~$t_C$.

We verify (N1) and (N2) for~$\alpha$.
Let $D$ be a component of $G-Z_{\alpha+1}$ that contains a ray from~$\cR$, and let $C$ be the component of $G-Z_\alpha$ containing~$D$. It contains a ray from~$\cR$.
All neighbours of $D$ lie in $C$ or are neighbours of~$C$. The former lie in $Z_{\alpha+1}\cap C=U_{t_C}$, and the latter in~$U(\theta_C)$.
As $\theta_C\cup\{t_C\}$ is a chain of $T^{\le\alpha}$, this proves~(N1).
Since $C$ is connected and $U_{t_C}\subseteq C\setminus D$ is non-empty, $D$ has a neighbour in $C\setminus D$, and such a neighbour lies in $Z_{\alpha+1}\cap C=U_{t_C}$ with $t_C\in T^\alpha$, which proves~(N2).

This completes the construction.
Let $T:=\bigcup_{\alpha<\omega_1}T^\alpha$ and $H:=G[U(T)]$. Every node of $T$ has countable height.
For $t\in T\setminus\{r\}$ we write $C_t$ for the component $C$ with $t=t_C$, so that $U_t\subseteq C_t$ and $\theta_{C_t}\subseteq\sdowncl t$.
By construction, for every $1\le\alpha<\omega_1$ the map $t\mapsto C_t$ is a bijection from $T^\alpha$ onto the set of components of $G-Z_\alpha$ that contain a ray from~$\cR$.

\medskip
We now establish some properties of the resulting partition tree $(T,\{U_t\colon t \in T\})$. The first property uses that the families $\cC_C$ are maximal.

\begin{lemma}\label{Maximality}
Let $1\le\alpha\le\omega_1$, let $C$ be a component of $G-Z_\alpha$, and let $K$ be an $\eps$--$Z_\alpha$ comb whose spine belongs to $\cR$ and whose interior lies in~$C$.
Then for every $\beta<\alpha$, only finitely many teeth of $K$ lie in~$Z_\beta$.
\end{lemma}

\begin{proof}
Suppose that infinitely many teeth of $K$ lie in $Z_\beta$ for some $\beta<\alpha$. Then $\beta\ge1$, as $Z_0=\emptyset$.
The teeth of $K$ are adjacent to the interior of~$K$, so they lie in~$N(C)$.
Let $C'$ be the component of $G-Z_\beta$ that contains~$C$. It contains the spine of~$K$, so $C'=C_t$ for some $t\in T^\beta$.
The teeth of $K$ in $Z_\beta$ lie in $N(C')\subseteq U(\theta_{C'})$.
So the spine of $K$ together with those paths of $K$ that end in $Z_\beta$ forms an $\eps$--$U(\theta_{C'})$ comb $K'$ in $G[C'\cup U(\theta_{C'})]$ whose spine belongs to~$\cR$.
The interiors of the combs in $\cC_{C'}$ lie in $U_{t_{C'}}\subseteq Z_{\beta+1}\subseteq Z_\alpha$, which the interior of $K'$ avoids as it lies in~$C$, and the teeth of $K'$ lie in~$Z_\beta$, which $U_{t_{C'}}$ avoids.
So $K'$ is internally disjoint from all combs in~$\cC_{C'}$, and $\cC_{C'}\cup\{K'\}$ contradicts the maximality of~$\cC_{C'}$.
\end{proof}

\begin{corollary}\label{StronglyCofinal}
\leavevmode
\begin{enumerate}[(i)]
\item If $t\in T$ has a predecessor~$p$, then all but finitely many teeth of every comb in $\cC_{C_t}$ lie in~$U_p$.
\item If $t\in T$ is a limit, then every comb in $\cC_{C_t}$ has teeth in parts $U_s$ with $s<t$ and $\height(s)$ arbitrarily large below~$\height(t)$.
\item Every ray of $\cR$ meets~$H$. %
\end{enumerate}
\end{corollary}

\begin{proof}
The combs in $\cC_{C_t}$ are $\eps$--$Z_{\height(t)}$ combs with spines in $\cR$ and interiors in~$C_t$, and their teeth lie in parts $U_s$ with $s\in\theta_{C_t}$, so $s<t$.

(i) By \cref{Maximality}, only finitely many teeth of such a comb lie in~$Z_{\height(p)}$.
The others lie in parts $U_s$ with $s\in\theta_{C_t}$ and $\height(s)=\height(p)$, and as $\theta_{C_t}\subseteq\sdowncl t$ is a chain, the only such node is~$p$.

(ii) This follows directly from \cref{Maximality}.

(iii) Suppose that a ray $R'\in\cR$ avoids $Z_{\omega_1}=V(H)$, and let $C$ be the component of $G-Z_{\omega_1}$ that contains it.
As in the construction, cutting infinitely many disjoint $R'$--$R$ paths at their first vertex outside $C$ gives an $\eps$--$Z_{\omega_1}$ comb $K$ with spine $R'$ and interior in~$C$.
Its teeth form a countable subset of $Z_{\omega_1}=\bigcup_{\beta<\omega_1}Z_\beta$, so infinitely many of them lie in $Z_\beta$ for some $\beta<\omega_1$, contradicting \cref{Maximality} for $\alpha=\omega_1$.
\end{proof}

\begin{proposition}\label{NPT}
The pair $(T,\{U_t\colon t\in T\})$ is a normal partition tree of~$H$.
\end{proposition}

\begin{proof}
The poset $T$ is an order tree, as we obtained it by recursively adding new nodes on top of down-closed chains.
The parts $U_t$ are non-empty, disjoint and connected by construction, so they partition $V(H)$.
Let $H'$ be the graph on $T$ in which $s\ne t$ are adjacent if $G$ contains a $U_s$--$U_t$ edge.
Then $T$ is normal in~$H'$.
Indeed, parts $U_s,U_t$ at the same level lie in distinct components $C_s,C_t$ and are not joined by an edge. If $\height(s)<\height(t)$ and $G$ has a $U_s$--$U_t$ edge, then its endvertex in $U_s\subseteq Z_{\height(t)}$ lies in $N(C_t)$, so $s\in\theta_{C_t}\subseteq\sdowncl t$.
It remains to show that the down-neighbourhood of every $t\ne r$ in $H'$ is cofinal in~$\sdowncl t$.
Every tooth of a comb in the non-empty family $\cC_{C_t}$ is adjacent to a vertex of the comb's interior, and hence of~$U_t$.
So if $t$ has a predecessor~$p$, then $p$ is a down-neighbour of $t$ by \cref{StronglyCofinal}\,(i), and $p$ is the maximum of~$\sdowncl t$.
If $t$ is a limit, its down-neighbours are cofinal in $\sdowncl t$ by \cref{StronglyCofinal}\,(ii).
\end{proof}

From now on we assume~$(\dagger)$.

\begin{lemma}\label{Claim1}
All parts $U_t$ are countable.
\end{lemma}

\begin{proof}
Suppose not, and let $t\in T$ be of minimal height such that $U_t$ is uncountable. Then $t\ne r$.
As $\height(t)<\omega_1$, the minimality of $\height(t)$ implies that $A:=U(\sdowncl t)$ is countable.
As $S_{C_t}$ is countable whenever $\cC_{C_t}$ is, the family $\cC_{C_t}$ is uncountable.
Its members are uncountably many internally disjoint $\eps$--$A$ combs with spines in~$\cR$.
By \cref{CountableCore}, this gives an $\aleph_1$-star-of-rays with leaf rays in~$\cR$, contrary to~$(\dagger)$.
\end{proof}

\begin{lemma}\label{Claim2}
All levels of $T$ are countable.
\end{lemma}

\begin{proof}
Suppose not, and let $\alpha$ be minimal such that $T^\alpha$ is uncountable.
By the minimality of $\alpha$ and \cref{Claim1}, the set $A:=Z_\alpha$ is countable.
Every part $U_t$ with $t\in T^\alpha$ contains the interior of a comb $K_t\in\cC_{C_t}$, which is an $\eps$--$A$ comb with spine in~$\cR$.
The combs $K_t$ are internally disjoint, as their interiors lie in the disjoint sets~$C_t$, and there are uncountably many of them.
By \cref{CountableCore} this gives an $\aleph_1$-star-of-rays with leaf rays in~$\cR$, contrary to~$(\dagger)$.
\end{proof}

\begin{lemma}\label{Claim3}
The level $T^\alpha$ is non-empty for every $\alpha<\omega_1$.
\end{lemma}

\begin{proof}
As $T^0=\{r\}$, we may assume that $\alpha\ge1$.
By the previous two lemmas, $Z_\alpha$ is countable.
So all but countably many of the $\aleph_1$ disjoint rays in $\cR$ avoid~$Z_\alpha$, and each of them lies in a component of $G-Z_\alpha$.
By construction, the normal partition tree was extended into such a component by a node of~$T^\alpha$.
\end{proof}

\begin{lemma}\label{Claim5}
For every non-empty down-closed chain $B$ of~$T$, the graph $G[U(B)]$ is one-ended and concentrated in its end.
In particular, $G[U(\downcl t)]$ is one-ended and concentrated in its end for every $t\in T$.
\end{lemma}

\begin{proof}
Write $B=\{b_\alpha\colon \alpha<\mu\}$ with $\height(b_\alpha)=\alpha$, where $1\le\mu\le\omega_1$, and let $H_\alpha:=G[U(\{b_\beta\colon \beta<\alpha\})]$ for $1\le\alpha\le\mu$.
We show by induction on $\alpha$ that $H_\alpha$ is one-ended and concentrated in its end. The case $\alpha=\mu$ is the assertion.
For $\alpha=1$, the graph $H_1=G[V(R)]$ is obtained from the ray $R$ by adding edges, so this holds by \cref{CombConcentrated}.

Let $\alpha=\beta+1$ with $\beta\ge1$, and assume that $H_\beta$ is one-ended and concentrated in its end.
To obtain $H_{\beta+1}$ from~$H_\beta$, we first add the combs in $\cC_{C_{b_\beta}}$.
Their teeth lie in~$H_\beta$, and all their other vertices lie in~$C_{b_\beta}$, which avoids~$H_\beta$. So by \cref{AddCombs} this yields a graph that is one-ended and concentrated in its end.
Then we add the tree $S_{C_{b_\beta}}$, in which a subset of the vertex set of this graph, and hence its vertex set, is dense. This keeps the graph one-ended and concentrated in its end, by \cref{AddCofinalTree}.
Finally, adding the remaining edges of $H_{\beta+1}$ keeps it so, by \cref{CombConcentrated}.

Let $\alpha$ be a limit, and assume that $H_\beta$ is one-ended and concentrated in its end for all $\beta<\alpha$.
Let $X$ be a finite set of vertices of~$H_\alpha$. By \cref{ConcentratedCriterion} it suffices to show that $H_\alpha-X$ has finitely many finite components and a single infinite component.
As $\alpha$ is a limit, there is $\beta<\alpha$ with $X\subseteq V(H_\beta)$.
Then $H_\beta-X$ has only finitely many finite components and a single infinite component~$D$.
We show that every part $U_{b_\gamma}$ with $\beta\le\gamma<\alpha$, which is connected and avoids~$X$, is joined to $D$ in $H_\alpha-X$.
Suppose not, and let $\gamma$ be minimal such that $U_{b_\gamma}$ is not joined to $D$ in $H_\alpha-X$.
A comb in $\cC_{C_{b_\gamma}}$ has infinitely many teeth in parts $U_{b_\delta}$ with $\delta<\gamma$, and only finitely many vertices lie in $X$ or in finite components of $H_\beta-X$.
So one of these teeth lies in $D$ or in a part $U_{b_\delta}$ with $\beta\le\delta<\gamma$, which is joined to $D$ in $H_\alpha-X$ by the minimality of~$\gamma$.
As the tooth is adjacent to a vertex of $U_{b_\gamma}$, the part $U_{b_\gamma}$ is joined to $D$ in $H_\alpha-X$, a contradiction.
Hence every vertex of $H_\alpha-X$ outside $H_\beta$ lies in the component of $H_\alpha-X$ containing~$D$, and the finite components of $H_\alpha-X$ are finite components of $H_\beta-X$.
\end{proof}

\begin{proposition}\label{AntichainStar}
Suppose that $T$ has an uncountable antichain.
Then $\cR$ has a subset $\cR'$ of size $\aleph_1$ whose ray graph $K(\cR')$ is complete.
\end{proposition}

\begin{proof}
Let $A\subseteq T\setminus\{r\}$ be an antichain of size~$\aleph_1$.
For each $a\in A$ choose a ray $R_a\in\cR$ with $V(R_a)\subseteq U_a$, for example the spine of a comb in~$\cC_{C_a}$.
By \cref{Claim5}, the graph $G[U(\downcl a)]$ is one-ended, so $R_a$ and $R$ are equivalent in it.
This is witnessed by an infinite set $\cP_a$ of disjoint $R_a$--$R$ paths in $G[U(\downcl a)]$.
Paths in $\cP_a$ do not meet any ray $R_{a'}$ with $a\ne a'\in A$, since $U_{a'}$ avoids $U(\downcl a)$, as $a$ and $a'$ are incomparable.
The rays $R$ and $R_a$ are disjoint, as they lie in distinct parts.
So $R$ is adjacent to every ray $R_a$ in the ray graph of $\{R\}\cup\{R_a\colon a\in A\}$, and by \cref{CentreDeletion} the set $\cR':=\{R_a\colon a\in A\}$ is as desired.
\end{proof}

If $G$ contains no $\aleph_1$-star-of-rays whose rays lie in~$\eps$, then it was shown in~\cite{Tietgen} that $T$ has no uncountable branch, and hence is an Aronszajn tree by \cref{Claim2,Claim3}.
It is consistent with ZFC that every Aronszajn tree has an uncountable antichain, that is, that there are no Suslin trees. This holds, for instance, if all Aronszajn trees are special, which is consistent by~\cite{BMR}.
With \cref{AntichainStar}, this is how the proof was originally completed~\cite[Theorem~4.10]{Tietgen}.

\section{An uncountable antichain}\label{sec_antichain}

In this section we keep the notation of \cref{sec_tree}, assume~$(\dagger)$, and show that $T$ has an uncountable antichain.
By \cref{Claim1,Claim2}, all parts and all levels of $T$ are countable, so $Z_\alpha$ is countable for every $\alpha<\omega_1$.

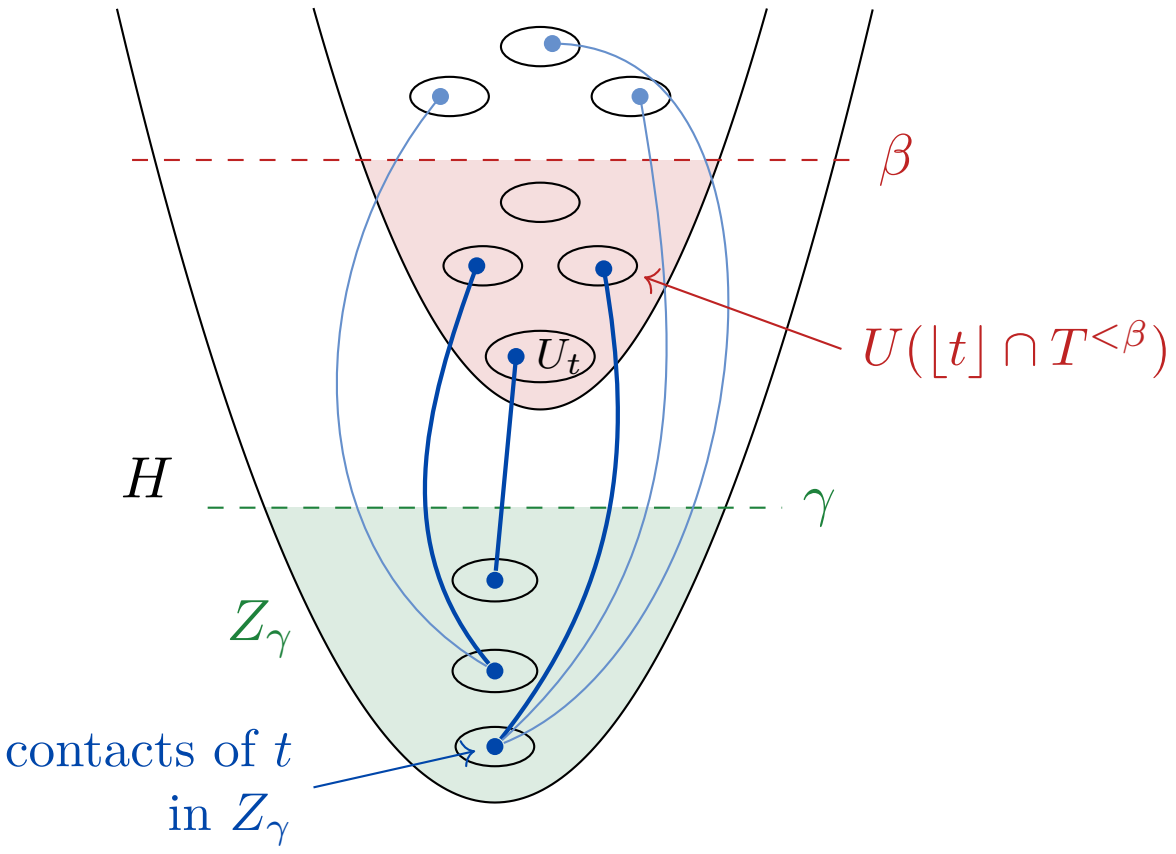
\begin{figure}[ht]
\centering
\begin{tikzpicture}[scale=1.0,
  dot/.style={circle,fill,inner sep=0pt,minimum size=3.2pt}]
\def\outline{plot[domain=-2.5:2.5,samples=80,smooth] (\x,{-0.25+0.84*\x*\x})}
\def\cone{plot[domain=-1.2:1.8,samples=80,smooth] (\x,{2.35+1.18*(\x-0.3)*(\x-0.3)})}
\begin{scope}
  \clip \outline -- cycle;
  \fill[fgreen!15] (-3,-1) rectangle (3,1.7);
\end{scope}
\begin{scope}
  \clip \cone -- cycle;
  \fill[fred!15] (-3,2) rectangle (3,4);
\end{scope}
\draw \outline;
\draw \cone;
\draw[fgreen,dashed] (-1.9,1.7) -- (1.9,1.7) node[right] {$\gamma$};
\draw[fred,dashed] (-2.4,4) -- (2.4,4) node[right] {$\beta$};
\draw (0,0.12) ellipse (0.26 and 0.13);
\draw (0,0.62) ellipse (0.28 and 0.14);
\draw (0,1.22) ellipse (0.28 and 0.14);
\draw (0.3,2.7) ellipse (0.36 and 0.17);
\node[font=\scriptsize] at (0.43,2.7) {$U_t$};
\draw (-0.08,3.3) ellipse (0.26 and 0.13);
\draw (0.68,3.3) ellipse (0.26 and 0.13);
\draw (0.3,3.72) ellipse (0.26 and 0.13);
\draw (-0.3,4.42) ellipse (0.26 and 0.13);
\draw (0.9,4.42) ellipse (0.26 and 0.13);
\draw (0.3,4.75) ellipse (0.26 and 0.13);
\node[dot,fblue] (zt) at (0,1.22) {};
\node[dot,fblue] (zm) at (0,0.62) {};
\node[dot,fblue] (zb) at (0,0.12) {};
\begin{scope}[fblue,thick]
  \draw (zt) -- (0.14,2.7) node[dot] {};
  \draw (zm) to[out=130,in=-110] (-0.12,3.3) node[dot] {};
  \draw[thin,fblue!60] (zm) to[out=150,in=-130] (-0.36,4.42) node[dot] {};
  \draw (zb) to[out=52,in=-80] (0.72,3.28) node[dot] {};
  \draw[thin,fblue!60] (zb) to[out=42,in=-80] (0.96,4.42) node[dot] {};
  \draw[thin,fblue!60] (zb) to[out=22,in=0] (0.38,4.77) node[dot] {};
\end{scope}
\node[fblue,align=right,font=\small,anchor=east] (lab) at (-1.2,-0.15) {contacts of $t$\\ in $Z_\gamma$};
\draw[fblue,->,shorten >=2pt] (lab.east) -- (zb);
\node[fred,font=\small] (blab) at (3.45,2.75) {$U(\upcl t\cap T^{<\beta})$};
\draw[fred,->,shorten >=2pt] (blab.west) -- (0.92,3.25);
\node[fgreen] at (-1.55,0.9) {$Z_\gamma$};
\node at (-2.3,1.9) {$H$};
\end{tikzpicture}
\caption{Every contact of $t$ in $Z_\gamma$ has a neighbour below~$\beta$.}
\label{fig_notation}
\end{figure}

For $t\in T$ and $\gamma<\omega_1$, the \emph{contacts} of $t$ in $Z_\gamma$ are the vertices in $N(U(\upcl t))\cap Z_\gamma$.
If $t'<t$ and $\height(t')\ge\gamma$, then every contact of $t$ in $Z_\gamma$ is a contact of~$t'$, as $U(\upcl t)\subseteq U(\upcl{t'})$ and $Z_\gamma$ avoids $U(\upcl{t'})$.
Every contact of $t$ has a neighbour in a part $U_s$ with $s\ge t$.
As $Z_\gamma$ is countable, there is therefore an ordinal $\beta$ with $\height(t)<\beta<\omega_1$ such that every contact of $t$ in $Z_\gamma$ has a neighbour in the \emph{band} $U(\upcl t\cap T^{<\beta})$ (\cref{fig_notation}).
By \cref{NPT,Bands}, every band $U(\upcl t\cap T^{<\beta})$ with $\beta>\height(t)$ is connected.

\begin{lemma}\label{Threading}
Suppose that there is $\gamma<\omega_1$ such that for every $\delta$ with $\gamma<\delta<\omega_1 $ there is some $t\in T^\delta$ with infinitely many contacts in~$Z_\gamma$.
Then $G$ contains an $\aleph_1$-star-of-rays all of whose leaf rays belong to~$\cR$.
\end{lemma}

\begin{proof}
For all $\delta$ with $\gamma<\delta<\omega_1$ choose $F(\delta)$ with $\delta<F(\delta)<\omega_1$ such that every contact in $Z_\gamma$ of every node $t\in T^\delta$ has a neighbour in the band $U(\upcl t\cap T^{<F(\delta)})$.
This is possible as $T^\delta$ is countable, by the observation at the start of this section.

\begin{claim}\label{CombClaim}
    For every $\beta>\gamma$ there are an ordinal $\beta'<\omega_1$ and an $\eps$--$Z_\gamma$ comb whose spine belongs to $\cR$ and whose interior lies in the parts $U_s$ with $\beta\le\height(s)\le\beta'$.
\end{claim}
\begin{proof}[Proof of claim]\renewcommand{\qedsymbol}{$\diamond$}
Let $\delta_0:=\beta$, let $\delta_{n+1}:=F(\delta_n)$ for $n\in\N$, and let $\beta':=\delta^*:=\sup_n\delta_n$, a limit (\cref{fig_levels}).
By assumption, some $t^*\in T^{\delta^*}$ has infinitely many contacts in~$Z_\gamma$. Choose distinct such contacts $z_0,z_1,\dots$.
For $n\in\N$ let $t_n$ be the node of $T^{\delta_n}$ below~$t^*$, and let $B_n:=U(\upcl{t_n}\cap T^{<\delta_{n+1}})$.
The bands $B_n$ are connected, pairwise disjoint (as distinct parts are disjoint and the height intervals $[\delta_n,\delta_{n+1})$ are disjoint), and they avoid $Z_\gamma$ and~$U_{t^*}$.
Each $z_n$ is a contact of~$t^*$, and hence of~$t_n$. So by the choice of $F$ it has a neighbour $a_n\in B_n$.

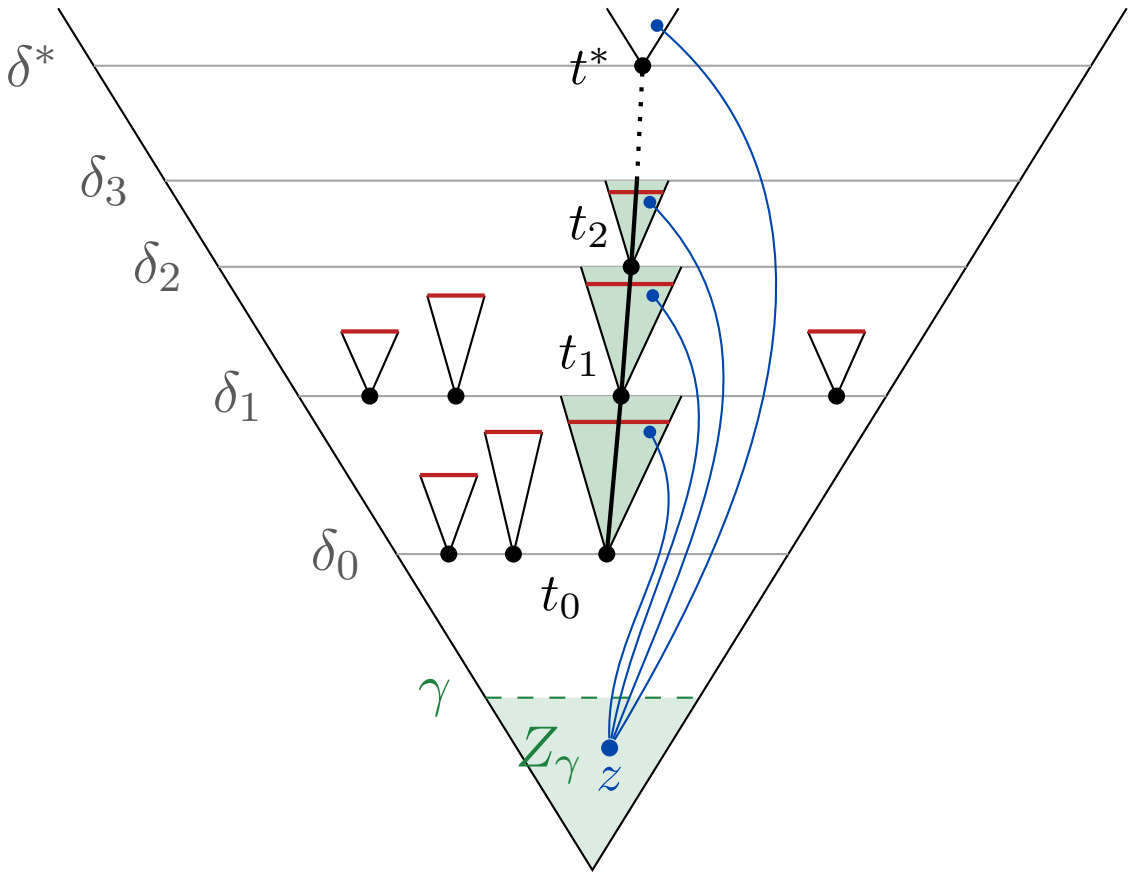
\begin{figure}[ht]
\centering
\begin{tikzpicture}[scale=0.95,
  dot/.style={circle,fill,inner sep=0pt,minimum size=3.2pt}]
  \def\lv#1#2{\draw[gray!70] (-0.62*#1,#1) -- (0.62*#1,#1); \node[left,gray!70!black] at (-0.62*#1-0.1,#1) {$#2$};}
  \fill[fgreen!15] (0,0) -- (-0.744,1.2) -- (0.744,1.2) -- cycle;
  \draw (-3.72,6) -- (0,0) -- (3.72,6);
  \draw[fgreen,dashed] (-0.744,1.2) -- (0.744,1.2);
  \node[left,fgreen] at (-0.84,1.2) {$\gamma$};
  \node[fgreen] at (-0.3,0.8) {$Z_\gamma$};
  \lv{2.2}{\delta_0}
  \lv{3.3}{\delta_1}
  \lv{4.2}{\delta_2}
  \lv{4.8}{\delta_3}
  \lv{5.6}{\delta^*}
  \foreach \x/\h in {-1.0/2.75,-0.55/3.05} {
    \draw (\x-0.2,\h) -- (\x,2.2) -- (\x+0.2,\h);
    \draw[fred,thick] (\x-0.2,\h) -- (\x+0.2,\h);
    \node[dot] at (\x,2.2) {};
  }
  \foreach \x/\h in {-1.55/3.75,-0.95/4.0,1.7/3.75} {
    \draw (\x-0.2,\h) -- (\x,3.3) -- (\x+0.2,\h);
    \draw[fred,thick] (\x-0.2,\h) -- (\x+0.2,\h);
    \node[dot] at (\x,3.3) {};
  }
  \foreach \lo/\hi/\xl/\xh/\w/\r in {2.2/3.3/0.1/0.2/0.42/3.12,3.3/4.2/0.2/0.27/0.35/4.08,4.2/4.8/0.27/0.31/0.22/4.72} {
    \fill[fgreen!25] (\xl,\lo) -- (\xh-\w,\hi) -- (\xh+\w,\hi) -- cycle;
    \draw (\xh-\w,\hi) -- (\xl,\lo) -- (\xh+\w,\hi);
    \pgfmathsetmacro{\f}{(\r-\lo)/(\hi-\lo)}
    \draw[fred,thick] ({\xl+\f*(\xh-\xl)-\f*\w},\r) -- ({\xl+\f*(\xh-\xl)+\f*\w},\r);
  }
  \draw[thick] (0.1,2.2) -- (0.2,3.3) -- (0.27,4.2) -- (0.31,4.8);
  \draw[thick,dotted] (0.31,4.8) -- (0.35,5.6);
  \node[dot,label={[font=\small,label distance=-1pt]below left:$t_0$}] at (0.1,2.2) {};
  \node[dot,label={[font=\small,label distance=-2pt]above left:$t_1$}] at (0.2,3.3) {};
  \node[dot,label={[font=\small,label distance=-2pt]above left:$t_2$}] at (0.27,4.2) {};
  \node[dot,label={[font=\small]left:$t^*$}] at (0.35,5.6) {};
  \draw (0.1,6.0) -- (0.35,5.6) -- (0.6,6.0);
  \node[dot,fblue,label={[fblue,font=\small,label distance=-2pt]below:$z$}] (z) at (0.12,0.85) {};
  \begin{scope}[fblue]
    \draw (z) to[out=92,in=-60] (0.4,3.05) node[dot,minimum size=2.4pt] {};
    \draw (z) to[out=80,in=-50] (0.42,4.0) node[dot,minimum size=2.4pt] {};
    \draw (z) to[out=69,in=-45] (0.4,4.65) node[dot,minimum size=2.4pt] {};
    \draw (z) to[out=59,in=-40] (0.45,5.88) node[dot,minimum size=2.4pt] {};
  \end{scope}
\end{tikzpicture}
\caption{A contact $z$ of $t^*$ in $Z_\gamma$ has a neighbour in every band~$B_n$ (green).}
\label{fig_levels}
\end{figure}

Now let $K^*\in\cC_{C_{t^*}}$, and let $R^*\in\cR$ be its spine. Then $V(R^*)\subseteq U_{t^*}$.
The teeth of $K^*$ lie in parts $U_s$ with $s\in\theta_{C_{t^*}}$, so $s<t^*$, and by \cref{Maximality} only finitely many of them lie in~$Z_{\delta_n}$, for every~$n$.
As $K^*$ has infinitely many teeth and $Z_{\delta^*}=\bigcup_nZ_{\delta_n}$, the set $I$ of those $n\in\N$ for which some tooth $y_n$ of $K^*$ lies in $Z_{\delta_{n+1}}\setminus Z_{\delta_n}$ is infinite.
For $n\in I$, the part containing $y_n$ is a part $U_s$ with $s<t^*$ and $\delta_n\le\height(s)<\delta_{n+1}$, so $t_n\le s$ and $y_n\in B_n$.
Let $P_n$ be the path of $K^*$ that ends in~$y_n$, and $Q_n$ a $y_n$--$a_n$ path in~$B_n$.
The paths $P_nQ_na_nz_n$ ($n\in I$) are disjoint. Indeed, the paths $P_n$ are disjoint and lie in $U_{t^*}$ except for their last vertices, the paths $Q_n$ lie in the disjoint bands~$B_n$, and the $z_n$ are distinct vertices of~$Z_\gamma$.
They meet $R^*$ only in their first vertex and $Z_\gamma$ only in their last.
So $R^*$ together with these paths is an $\eps$--$Z_\gamma$ comb with spine $R^*\in\cR$, whose interior lies in $U_{t^*}\cup\bigcup_nB_n$, as desired (\cref{fig_comb}).    
\end{proof}

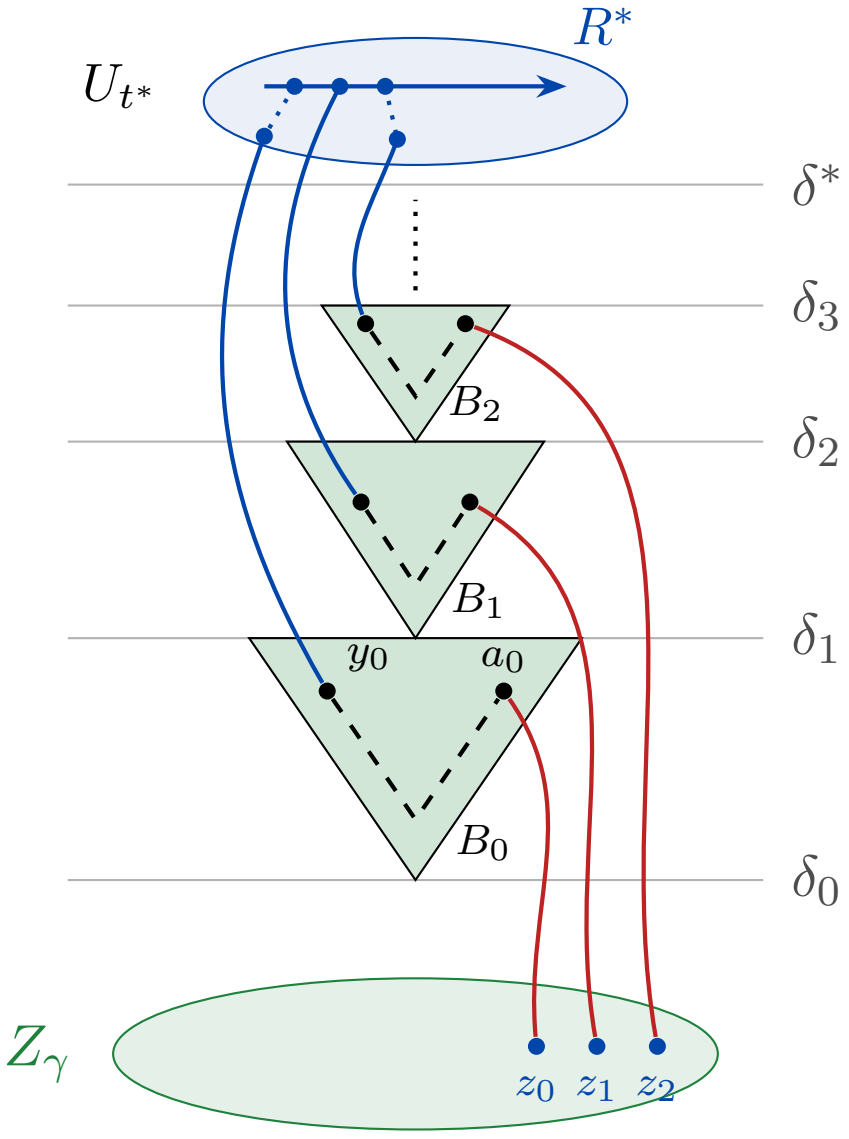
\begin{figure}[ht]
\centering
\begin{tikzpicture}[scale=1.0,
  dot/.style={circle,fill,inner sep=0pt,minimum size=3.2pt}]
  \def\lv#1#2{\draw[gray!60] (-2.3,#1) -- (2.3,#1); \node[right,gray!60!black] at (2.35,#1) {$#2$};}
  \lv{1.6}{\delta_0}
  \lv{3.2}{\delta_1}
  \lv{4.5}{\delta_2}
  \lv{5.4}{\delta_3}
  \lv{6.2}{\delta^*}
  \draw[fgreen,fill=fgreen!12] (0,0.45) ellipse (2.0 and 0.5);
  \node[fgreen] at (-2.5,0.45) {$Z_\gamma$};
  \foreach \lo/\hi/\w/\n in {1.6/3.2/1.1/0,3.2/4.5/0.85/1,4.5/5.4/0.62/2} {
    \draw[fill=fgreen!20] (0,\lo) -- (-\w,\hi) -- (\w,\hi) -- cycle;
  }
  \draw[dotted,thick] (0,5.5) -- (0,6.1);
  \draw[fblue,fill=fblue!8] (0,6.75) ellipse (1.4 and 0.42);
  \draw[fblue,thick,-{Stealth[length=2mm]}] (-1.0,6.85) -- (1.0,6.85);
  \node[fblue,font=\small] at (1.25,7.25) {$R^*$};
  \node[font=\small] at (-1.95,6.85) {$U_{t^*}$};
  \foreach \s in {-0.8,-0.5,-0.2} { \node[dot,fblue] at (\s,6.85) {}; }
  \node[dot,label={[font=\scriptsize,label distance=-2pt]above right:$y_0$}] (y0) at (-0.584,2.85) {};
  \node[dot] (y1) at (-0.36,4.1) {};
  \node[dot] (y2) at (-0.33,5.28) {};
  \node[dot,label={[font=\scriptsize,label distance=-2pt]above:$a_0$}] (a0) at (0.584,2.85) {};
  \node[dot] (a1) at (0.36,4.1) {};
  \node[dot] (a2) at (0.33,5.28) {};
  \draw[fblue,thick,dotted] (-0.8,6.85) -- (-1.0,6.52);
  \node[dot,fblue] at (-1.0,6.52) {};
  \draw[fblue,thick] (-1.0,6.52) to[out=-110,in=120] (y0);
  \draw[fblue,thick] (-0.5,6.85) to[out=-118,in=125] (y1);
  \draw[fblue,thick,dotted] (-0.2,6.85) -- (-0.12,6.5);
  \node[dot,fblue] at (-0.12,6.5) {};
  \draw[fblue,thick] (-0.12,6.5) to[out=-110,in=110] (y2);
  \draw[thick,dashed] (y0) -- (0,2.0) -- (a0);
  \draw[thick,dashed] (y1) -- (0,3.55) -- (a1);
  \draw[thick,dashed] (y2) -- (0,4.8) -- (a2);
  \node[font=\scriptsize] at (0.45,1.85) {$B_0$};
  \node[font=\scriptsize] at (0.42,3.45) {$B_1$};
  \node[font=\scriptsize] at (0.4,4.75) {$B_2$};
  \node[dot,fblue,label={[fblue,font=\scriptsize]below:$z_0$}] (z0) at (0.8,0.5) {};
  \node[dot,fblue,label={[fblue,font=\scriptsize]below:$z_1$}] (z1) at (1.2,0.5) {};
  \node[dot,fblue,label={[fblue,font=\scriptsize]below:$z_2$}] (z2) at (1.6,0.5) {};
  \draw[fred,thick] (a0) to[out=-55,in=95] (z0);
  \draw[fred,thick] (a1) to[out=-30,in=100] (z1);
  \draw[fred,thick] (a2) to[out=-20,in=100] (z2);
\end{tikzpicture}
\caption{The comb with spine $R^*$ in the proof of \cref{Threading}.}
\label{fig_comb}
\end{figure}

Now choose recursively, for $\xi<\omega_1$, an ordinal $\beta_\xi>\gamma$ larger than $\beta'_\eta$ for all $\eta<\xi$, and apply \cref{CombClaim} with $\beta=\beta_\xi$.
This gives an ordinal $\beta'_\xi$ and an $\eps$--$Z_\gamma$ comb $K_\xi$ whose spine belongs to~$\cR$ and whose interior lies in the parts $U_s$ with $\beta_\xi\le\height(s)\le\beta'_\xi$.
The intervals $[\beta_\xi,\beta'_\xi]$ are pairwise disjoint, so the combs $K_\xi$ are internally disjoint $\eps$--$Z_\gamma$ combs.
As $Z_\gamma$ is countable, \cref{CountableCore} gives an $\aleph_1$-star-of-rays whose leaf rays are spines of combs~$K_\xi$ and hence belong to~$\cR$.
\end{proof}

The following argument adapts the proof of~\cite[Theorem~4.6]{KurkofkaPitz}, where a similar regressive map is combined with a theorem of Todor\v{c}evi\'c~\cite[Theorem~2.4]{Todorcevic81}. As we only need an antichain, a single application of the pressing-down lemma suffices.

\begin{lemma}\label{FodorAntichain}
Suppose that for every $\gamma<\omega_1$ there is a later level $\lambda(\gamma)$ with $\gamma < \lambda(\gamma)< \omega_1$ such that every node of $T^{\lambda(\gamma)}$ has only finitely many contacts in~$Z_\gamma$.
Then $T$ has an uncountable antichain.
\end{lemma}

\begin{proof}
Let $\Lambda\subseteq\omega_1$ be the set of non-zero countable limit ordinals.
For every $\ell\in\Lambda$ choose a node $s_\ell\in T^{\lambda(\ell)}$, which is possible by \cref{Claim3}, and let $t_\ell$ be the node of $T^\ell$ below~$s_\ell$. It is a limit.
The finitely many contacts of $s_\ell$ in $Z_\ell$ lie in parts of height less than~$\ell$.
By \cref{NPT}, the down-neighbours of $t_\ell$ in the $T$-graph of the normal partition tree are cofinal in~$\sdowncl{t_\ell}$.
So $t_\ell$ has a down-neighbour $p_\ell$ whose height $f(\ell)$ is larger than the heights of all parts that contain contacts of $s_\ell$ in~$Z_\ell$ (\cref{fig_fodor}).
Then $f(\ell)<\ell$, and $G$ has an edge between $U_{p_\ell}$ and~$U_{t_\ell}$. Let $x_\ell$ be its endvertex in~$U_{p_\ell}$.

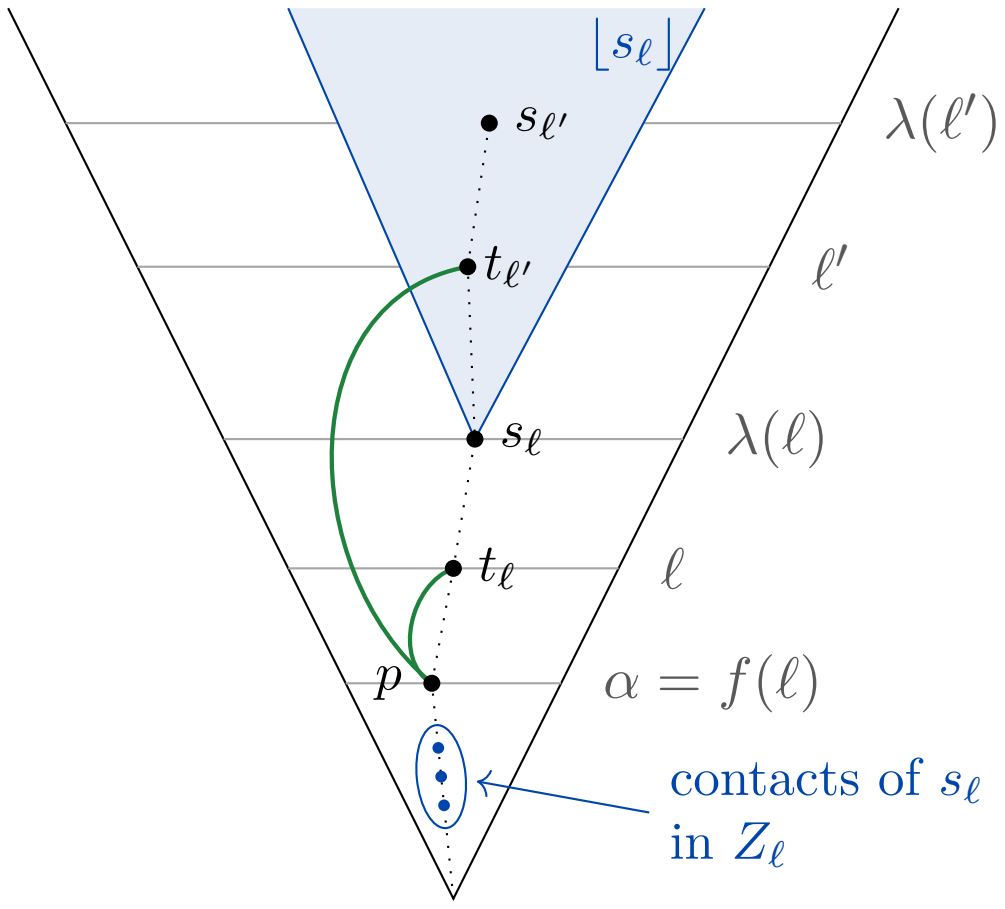
\begin{figure}[ht]
\centering
\begin{tikzpicture}[scale=0.95,
  dot/.style={circle,fill,inner sep=0pt,minimum size=3.2pt}]
  \def\lv#1#2{\draw[gray!70] (-#1/2,#1) -- (#1/2,#1); \node[right,gray!70!black] at (#1/2+0.15,#1) {$#2$};}
  \draw (-3.1,6.2) -- (0,0) -- (3.1,6.2);
  \lv{1.5}{\alpha=f(\ell)}
  \lv{2.3}{\ell}
  \lv{3.2}{\lambda(\ell)}
  \lv{4.4}{\ell'}
  \lv{5.4}{\lambda(\ell')}
  \coordinate (p) at (-0.15,1.5);
  \coordinate (tl) at (0,2.3);
  \coordinate (sl) at (0.15,3.2);
  \coordinate (tll) at (0.1,4.4);
  \coordinate (sll) at (0.25,5.4);
  \fill[fblue!10] (sl) -- (-1.15,6.2) -- (1.75,6.2) -- cycle;
  \draw[fblue] (-1.15,6.2) -- (sl) -- (1.75,6.2);
  \node[fblue,font=\small] at (1.25,5.95) {$\upcl{s_\ell}$};
  \draw[dotted] (0,0) -- (p) -- (tl) -- (sl) -- (tll) -- (sll);
  \draw[fgreen,thick] (tl) to[out=-160,in=150] (p);
  \draw[fgreen,thick] (tll) to[out=-170,in=140,looseness=1.1] (p);
  \node[dot,label={[font=\small]left:$p$}] at (p) {};
  \node[dot,label={[font=\small,label distance=-1pt]right:$t_\ell$}] at (tl) {};
  \node[dot,label={[font=\small,label distance=-1pt]right:$s_\ell$}] at (sl) {};
  \node[dot,label={[font=\small,label distance=0.5pt,fill=fblue!10,inner sep=0.5pt]right:$t_{\ell'}$}] at (tll) {};
  \node[dot,label={[font=\small,label distance=-1pt]right:$s_{\ell'}$}] at (sll) {};
  \draw[fblue,rotate around={5.7:(-0.085,0.85)}] (-0.085,0.85) ellipse (0.17 and 0.36);
  \foreach \y in {0.65,0.85,1.05} {\node[dot,fblue,minimum size=2.2pt] at (-0.1*\y,\y) {};}
  \node[fblue,font=\small,align=left] (cl) at (2.6,0.6) {contacts of $s_\ell$\\ in $Z_\ell$};
  \draw[fblue,->,shorten >=2pt] (cl.west) -- (0.09,0.83);
\end{tikzpicture}
\caption{The claim in the proof of \cref{FodorAntichain}.}
\label{fig_fodor}
\end{figure}

The map $f$ is regressive on~$\Lambda$, so by the pressing-down lemma~\cite[Theorem~8.7]{Jech} it is constant on an uncountable set $\Lambda_0\subseteq\Lambda$, with value~$\alpha$, say.
As $T^\alpha$ is countable, there are an uncountable set $\Lambda'\subseteq\Lambda_0$ and a node $p\in T^\alpha$ such that $p_\ell=p$ for all $\ell\in\Lambda'$.

\emph{If $\ell<\ell'$ in $\Lambda'$ satisfy $\lambda(\ell)<\ell'$, then $s_\ell$ and $s_{\ell'}$ are incomparable.}
Otherwise $s_\ell<s_{\ell'}$, as $\height(s_\ell)=\lambda(\ell)<\ell'<\lambda(\ell')=\height(s_{\ell'})$.
As $t_{\ell'}$ and $s_\ell$ both lie below $s_{\ell'}$ and $\height(s_\ell)<\ell'=\height(t_{\ell'})$, we have $s_\ell<t_{\ell'}$, so $U_{t_{\ell'}}\subseteq U(\upcl{s_\ell})$.
The vertex $x_{\ell'}\in U_p$ has a neighbour in~$U_{t_{\ell'}}$, and $x_{\ell'}$ lies outside $U(\upcl{s_\ell})$, as $p<t_\ell<s_\ell$, and in~$Z_\ell$, as $\height(p)<\height(t_\ell)=\ell$.
So $x_{\ell'}$ is a contact of $s_\ell$ in~$Z_\ell$, and hence lies in a part of height less than $f(\ell)=\height(p)$, which contradicts $x_{\ell'}\in U_p$.

Choosing its elements recursively, we find an uncountable set $\Lambda''\subseteq\Lambda'$ such that $\lambda(\ell)<\ell'$ for all $\ell<\ell'$ in~$\Lambda''$.
By the claim, the nodes $s_\ell$ with $\ell\in\Lambda''$ form an uncountable antichain.
\end{proof}

\begin{theorem}\label{AntichainTheorem}
Assume~$(\dagger)$.
Then $T$ has an uncountable antichain.
\end{theorem}

\begin{proof}
By~$(\dagger)$, the conclusion of \cref{Threading} fails, so its assumption fails as well.
Hence for every $\gamma<\omega_1$ there is a level $\delta>\gamma$ such that every node of $T^\delta$ has only finitely many contacts in~$Z_\gamma$.
This is the assumption of \cref{FodorAntichain}, which gives an uncountable antichain in~$T$.
\end{proof}

\begin{proof}[Proof of \cref{MainTheorem} for $|\cR|=\aleph_1$]
If $G$ contains an $\aleph_1$-star-of-rays all of whose leaf rays belong to~$\cR$, these leaf rays have a complete ray graph by \cref{CentreDeletion}.
Otherwise $(\dagger)$ holds, and \cref{AntichainTheorem,AntichainStar} yield the desired set~$\cR'$.
\end{proof}

\section{\texorpdfstring{Sets of more than $\aleph_1$ rays}{Sets of more than aleph1 rays}}\label{sec_higher}

A \emph{set mapping} on a set $S$ assigns to every $x\in S$ a set $F(x)\subseteq S$ with $x\notin F(x)$.
A subset $S'\subseteq S$ is \emph{free} if $x\notin F(y)$ for all $x,y\in S'$.

\begin{theorem}[{Hajnal~\cite[Theorem~1]{Hajnal61}}]\label{FreeSet}
Let $S$ be an infinite set such that $|S|=\mathfrak m$.
Let $F$ be a set mapping on $S$ such that $|F(x)|<\mathfrak n$ for every $x\in S$, where $\mathfrak n<\mathfrak m$.
Then there exists a free subset $S'$ of $S$ such that $|S'|=\mathfrak m$.
\end{theorem}

In graph-theoretic terms, a set mapping $F$ on $S$ is a directed graph on~$S$ without loops, with an edge from each $x$ to every vertex in~$F(x)$, and a free set is an independent set of this graph, a set of vertices no two of which are joined by an edge in either direction.
So \cref{FreeSet} says that a loopless directed graph on $\mathfrak m$ vertices whose out-degrees are all less than some $\mathfrak n<\mathfrak m$ has an independent set of size~$\mathfrak m$.
The theorem fails for $\mathfrak n=\mathfrak m=\aleph_1$. For instance, the set mapping $\alpha\mapsto\{\beta\colon \beta<\alpha\}$ on~$\omega_1$, the transitive tournament on~$\omega_1$, has countable out-degrees but no independent set of size two.

\begin{theorem}\label{HigherDegree}
Let $\eps$ be an end of a graph~$G$, let $\kappa>\aleph_1$ be a cardinal, let $\cR$ be a set of $\kappa$ disjoint rays in~$\eps$, and let $R_c\in\eps$ be a ray.
Then $\cR$ has a subset $\cR'$ of size $\kappa$ such that $R_c$ avoids every ray in $\cR'$ and is adjacent to each of them in $K(\cR'\cup\{R_c\})$.
\end{theorem}

\begin{proof}
As $R_c$ is countable and the rays in $\cR$ are disjoint, only countably many rays in $\cR$ meet~$R_c$. Deleting them, we may assume that no ray in $\cR$ meets~$R_c$.
For every $R\in\cR$, the rays $R$ and $R_c$ are equivalent, so there is an infinite set $\cP_R$ of disjoint $R$--$R_c$ paths.
Let $W_R$ be the set of those vertices of the paths in $\cP_R$ that do not lie on~$R$. It is countable.
Let $F(R)$ be the set of rays $R'\in\cR\setminus\{R\}$ that meet~$W_R$.
As the rays in $\cR$ are disjoint, $F(R)$ is countable. So $F$ is a set mapping on $\cR$ with $|F(R)|<\aleph_1<\kappa$ for every~$R$, and by \cref{FreeSet} there is a free set $\cR'\subseteq\cR$ of size~$\kappa$.

Let $R\in\cR'$.
Every path in $\cP_R$ meets $R$ only in its first vertex and $R_c$ only in its last, and its other vertices lie in~$W_R$, which no ray in $\cR'\setminus\{R\}$ meets as $\cR'$ is free.
So the paths in $\cP_R$ meet no ray in $\cR'\cup\{R_c\}$ other than $R$ and~$R_c$, and $R_c$ is adjacent to $R$ in $K(\cR'\cup\{R_c\})$.
\end{proof}

\begin{proof}[Proof of \cref{MainTheorem} for $|\cR|>\aleph_1$]
Choose $R_c\in\cR$ and apply \cref{HigherDegree} to $\cR\setminus\{R_c\}$.
The resulting set $\cR'$ has size $|\cR|$, and $K(\cR')$ is complete by \cref{CentreDeletion}.
\end{proof}

\end{document}